\documentclass{amsart}
\usepackage[T1]{fontenc}
\usepackage[english]{babel}
\usepackage{amsmath,amssymb,amsthm,graphicx,tikz,hyperref}
\hypersetup{hidelinks}
\allowdisplaybreaks[2]
\theoremstyle{plain}
\newtheorem{theorem}{Theorem}
\newtheorem{lemma}[theorem]{Lemma}

\newtheorem{conjecture}[theorem]{Conjecture}
\theoremstyle{definition}
\newtheorem{definition}{Definition}[section]
\newcommand{\norm}[1]{\left\lVert#1\right\rVert_1}
\begin{document}
\title[Minimal FIETs with $\lfloor d/2\rfloor-1$ ergodic measures]{Realizing $\lfloor d/2\rfloor-1$ Ergodic Measures in Minimal Exchanges of $d$ Intervals with Flips}
\author{Aleksei Kobzev}
\address{Faculty of Mathematics, National Research University Higher School of Economics, Usacheva St. 6, 119048 Moscow, Russia}
\email{akobzev@hse.ru}
\date{}
\begin{abstract}
For each $n\ge3$ we construct minimal interval exchange transformations
with flips on $2n$ and on $2n+1$ intervals with exactly $n-1$ ergodic
invariant probability measures. In the even case we distinguish the
measures by estimating the frequencies of visits to selected intervals.
The odd case follows by taking a first return to a shorter interval.
\end{abstract}
\maketitle

\section{Introduction}\label{sec:introduction}
\subsection{Overview of the main result}
An interval exchange transformation (IET) rearranges finitely many
subintervals of an interval by translations. An interval exchange
transformation with flips (FIET) rearranges them by isometries, at
least one of which reverses orientation.

To see how an IET arises from a surface flow, take a horizontal
interval transverse to the vertical flow on a translation surface.
Starting at a point of the interval, follow its trajectory until it
first meets the interval again. This defines the first return map.
On each interval of continuity the return is a translation, so the
resulting map is an IET.

A FIET admits a similar description on a nonorientable surface
\cite[Section~1.1]{ST18}. The flow gives a direction along each
trajectory, but the transverse orientation may be reversed on return.
On a flipped branch, two points therefore return to the interval
in the reverse order.

For a fixed number $d$ of
intervals of continuity, we study which numbers of ergodic invariant
probability measures can be realized by a minimal FIET.

For IETs with a fixed irreducible permutation,
Lebesgue almost every choice of lengths gives a uniquely ergodic
transformation~\cite{Masur1982,Veech1982}. M.~Keane constructed a minimal
IET on four intervals with two ergodic invariant probabilities by
following successive induced maps and comparing the frequencies of
visits to the original intervals~\cite{Keane1977}. A.~B.~Katok's genus
bound~\cite{Kt} gives a topological restriction on this number.
If a minimal IET is the first return map of
the vertical flow to a horizontal transversal on a translation surface
of genus $g$, then it has at most $g$ ergodic invariant probability
measures. For the suspension of such an IET on $d$ intervals,
$g\le\lfloor d/2\rfloor$. Examples attaining the genus bound
are known for surface flows~\cite{Sataev1975}, and J.~Fickenscher gave
explicit constructions in each Rauzy class~\cite{Fickenscher2014}.

A.~Nogueira proved that, for a fixed irreducible signed permutation
with at least one flip, the FIET has a periodic point for Lebesgue
almost every choice of lengths~\cite{Nogueira1989}. Thus the length
vectors that give minimal FIETs form a set of Lebesgue measure zero. A.~Skripchenko and
S.~Troubetzkoy estimated its Hausdorff dimension~\cite{ST18}. Their lower
bound uses an extension of a minimal IET $S$ on
$d-1$ intervals. They adjoin to $I$ a new interval $J$ of the same length
as the subinterval whose image under $S$ is leftmost.
The extended map sends this subinterval onto $J$ by a reflection
and sends $J$ onto the original image by a second reflection.
On every other subinterval of $I$, the extended map agrees with $S$.
Thus the first return map to $I$ agrees
with $S$ away from the endpoints. The extension preserves minimality
and the number of ergodic invariant probabilities. Choosing $S$ with
a prescribed number of such measures gives minimal FIETs with that
number of measures. The equality of the lengths of $J$ and the selected
subinterval places these examples on a hyperplane in the length simplex.

A.~Linero Bas and G.~Soler
L\'opez constructed minimal non-uniquely ergodic examples directly
by signed Rauzy induction, first on ten intervals~\cite{BL23} and
then on six~\cite{BL25}. For four intervals, A.~Linero Bas and
G.~Soler L\'opez proved that every transitive FIET is uniquely ergodic~\cite[Main Theorem]{BL26}.
The case of three ergodic invariant probability measures on eight
intervals was studied in~\cite{KobzevThree}. For every $n\ge3$, we
give an explicit irreducible signed permutation on $2n$ intervals and
a Rauzy path that yields a minimal FIET with exactly $n-1$ ergodic
invariant probability measures. The first return of this FIET to a
shorter interval gives the same number of measures on $2n+1$ intervals.

We count the genuine intervals of continuity. Minimality means that
every orbit, continued in both directions as long as it is defined,
is dense.

\begin{theorem}\label{main}
For every integer $d\ge5$ there exists an irreducible minimal FIET
on $d$ intervals with exactly $\lfloor d/2\rfloor-1$ distinct ergodic
invariant probability measures.
\end{theorem}

It follows from~\cite{DF22,FHZ26} that a minimal FIET on
$d$ intervals admits at most $\lfloor d/2\rfloor$ distinct
ergodic invariant probability measures.

For five intervals the stated number is one. A proper minimal uniquely
ergodic example is given by \cite[Theorem~3.3]{EPS17}.
For $d\ge6$ write $d=2n$ or $d=2n+1$, with $n\ge3$. We construct
examples with $n-1$ measures in both cases.
Thus $\lfloor d/2\rfloor-1$ is a lower bound for the largest number
of ergodic invariant probabilities attainable on $d$ intervals.

For $d=2n$, we insert repeated loops into a path in the signed
Rauzy diagram. The columns of the resulting matrix products record
visits to the original intervals. They fall into $n-1$ groups, and
the normalized columns in each group have a common limit. Following
M.~Keane's argument with return towers~\cite[Theorem~7]{Keane1977},
we express the interval masses of every invariant probability as a
convex combination of these limits. Estimates on the induced intervals
show that each limit is an extreme point of the set of mass vectors.

\subsection{Applications of FIETs}
C.~Danthony and
A.~Nogueira used the related formalism of linear involutions to study
compact leaves of measured foliations on nonorientable
surfaces~\cite{DN90}. Another source of examples is triangle tiling
billiards, where P.~Hubert and O.~Paris-Romaskevich used FIETs
to describe escaping trajectories~\cite{HP22}.

\subsection{Organization of the paper}
Section~\ref{sec:fiet} fixes the conventions for signed permutations,
Rauzy induction and transition matrices. In
Sections~\ref{subsec:even-path} and~\ref{subsec:matrix} we give the
even path and compute its matrix. Section~\ref{subsec:frequencies}
estimates the visiting frequencies. Section~\ref{subsec:count} identifies
the ergodic probabilities and completes the proof in even dimension. Section~\ref{sec:odd} treats the first return on a shorter
interval.

\subsection{Acknowledgments}
I am deeply grateful to A.~Skripchenko for suggesting the problem and for her constant guidance and encouragement throughout the preparation of this paper.
I acknowledge the use of OpenAI's GPT in this work.
The research leading to these results has received funding from the Basic Research Program at HSE University (HSE-BR-2025-62).

\section{Interval Exchange Transformations with Flips}\label{sec:fiet}

In this section, we recall the basic definitions of IETs and FIETs
and describe Rauzy induction and the corresponding transition matrices.

\subsection{Basic definitions}
\begin{definition}[Interval exchange]
Let $\lambda_1,\ldots,\lambda_d>0$ have sum one, and let
$\pi_0,\pi_1$ be two orderings of the labels $1,\ldots,d$.
Let $I=(0,1)$. Consider two collections of pairwise disjoint open
subintervals of $I$, denoted by $I_1,\ldots,I_d$ and $J_1,\ldots,J_d$,
ordered according to $\pi_0$ and $\pi_1$, respectively, with
\[
  |I_i|=|J_i|=\lambda_i,\qquad 1\le i\le d.
\]
Each of the sets
\[
  I\setminus\bigcup_{i=1}^{d} I_i
  \qquad\text{and}\qquad
  I\setminus\bigcup_{i=1}^{d} J_i
\]
consists of exactly $d-1$ interior endpoints.
The \emph{interval exchange transformation} (IET) with these data
maps each $I_i$ onto $J_i$ by translation.
\end{definition}

\begin{definition}[Interval exchange with flips]
Let $F$ be a nonempty subset of $\{1,\ldots,d\}$.
Write $I_i=(a_i,b_i)$ and $J_i=(c_i,d_i)$.
Following A.~Nogueira~\cite[Section~1, p.~515]{Nogueira1989}, we define
\[
  T(x)=
  \begin{cases}
    x-a_i+c_i, & i\notin F,\\
    b_i-x+c_i, & i\in F,
  \end{cases}
  \qquad x\in I_i.
\]
The resulting map $T$ is an \emph{interval exchange transformation
with flips} (FIET), and $F$ is its \emph{flip set}.
The two rows together with $F$ form the signed permutation.
\end{definition}

For $i\in F$, the order of the endpoints is reversed in the sense that
\[
  \lim_{x\to a_i^+}T(x)=d_i,\qquad
  \lim_{x\to b_i^-}T(x)=c_i.
\]
The map
\[
  T:\bigcup_{i=1}^{d}I_i\longrightarrow\bigcup_{i=1}^{d}J_i
\]
is a bijection. Thus $T$ is undefined at the endpoints of the $I_i$,
while $T^{-1}$ is undefined at the endpoints of the $J_i$.

For $x\in I$, we define its orbit by
\[
  \mathcal O_T(x)=
  \{T^k(x): k\in\mathbb Z\text{ and }T^k(x)\text{ is defined}\},
  \qquad T^0(x)=x.
\]
We say that $T$ is \emph{minimal} if $\mathcal O_T(x)$ is dense in $I$
for every $x\in I$.
The permutation is \emph{irreducible} if for every $1\le k<d$ the
first $k$ labels of the two rows form different sets. The FIET is
\emph{proper} if the one-sided limits at every interior subdivision
point are distinct. This is how we count intervals in Theorem~\ref{main}.

Figure~\ref{fig:intro-exchange} compares an IET and a FIET with the
same permutation and length vector.

\definecolor{introOne}{HTML}{C32D30}
\definecolor{introTwo}{HTML}{235CB8}
\definecolor{introThree}{HTML}{23833B}
\tikzset{introLabel1/.style={color=introOne},introLabel2/.style={color=introTwo},
  introLabel3/.style={color=introThree}}
\newcommand{\introbranch}[6]{%
  \begin{scope}[yshift=#1 cm]
    \draw[introLabel#4,#5,shorten <=1.5pt,shorten >=1.5pt,ultra thick]
      (#2,0) -- (#3,0);
    \node[above,inner sep=1pt] at ({(#2+#3)/2},0.03) {$#6$};
  \end{scope}}
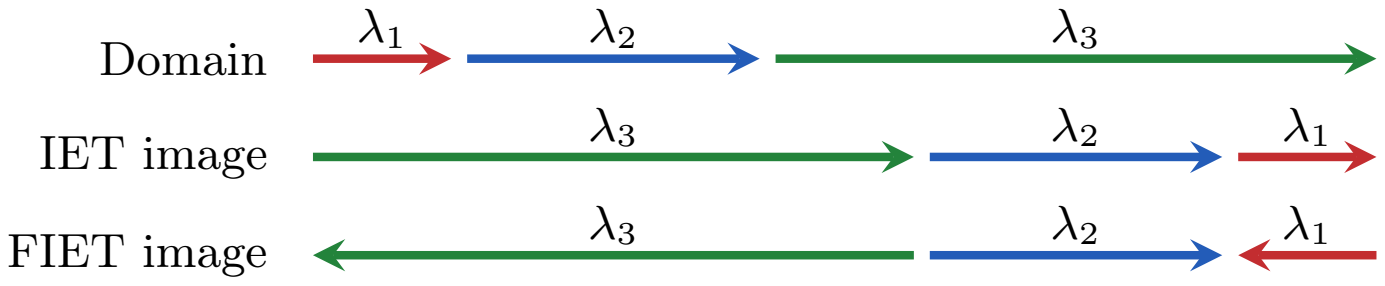
\begin{figure}[htbp]
\centering
\begin{tikzpicture}[x=1.02cm,>=stealth,font=\small]
  \node[anchor=east] at (-0.12,0) {Domain};
  \introbranch{0}{0}{1}{1}{->}{\lambda_1}\introbranch{0}{1}{3}{2}{->}{\lambda_2}\introbranch{0}{3}{7}{3}{->}{\lambda_3}
  \node[anchor=east] at (-0.12,-0.65) {IET image};
  \introbranch{-0.65}{0}{4}{3}{->}{\lambda_3}\introbranch{-0.65}{4}{6}{2}{->}{\lambda_2}\introbranch{-0.65}{6}{7}{1}{->}{\lambda_1}
  \node[anchor=east] at (-0.12,-1.30) {FIET image};
  \introbranch{-1.30}{0}{4}{3}{<-}{\lambda_3}\introbranch{-1.30}{4}{6}{2}{->}{\lambda_2}\introbranch{-1.30}{6}{7}{1}{<-}{\lambda_1}
\end{tikzpicture}
\caption{An IET and a FIET with the same permutation and length vector.
The arrows in the image rows indicate the orientation of each branch.}\label{fig:intro-exchange}
\end{figure}

A probability measure $\mu$ is \emph{invariant} if
$\mu(T^{-1}B)=\mu(B)$ for every Borel set $B$. It is \emph{ergodic}
if every measurable set invariant up to $\mu$-measure zero has measure
zero or one. For distinct ergodic probabilities, typical orbits can visit the same
intervals with different limiting frequencies, even when both orbits
are dense.

\subsection{Right Rauzy induction}
We use right Rauzy induction~\cite{Rauzy1979} in the form described
for FIETs by A.~Nogueira~\cite[Section~2,
p.~517]{Nogueira1989}. Compare the rightmost intervals in the two rows.
If their lengths are equal, the induction step is undefined. Otherwise,
let $w$ be the label of the longer interval (the winner) and $\ell$
the label of the shorter one (the loser).

Remove a segment of length $\lambda_\ell$ from the right end of $I$.
The induced map is the first return to the remaining interval. Each
returning point $x$ is sent to $T^k(x)$, where $k$ is the least positive
integer for which $T^k(x)$ lies in that interval.
Before rescaling, the new lengths are
\[
  \lambda'_w=\lambda_w-\lambda_\ell,\qquad
  \lambda'_i=\lambda_i\quad(i\ne w).
\]

\noindent\textit{Move $a$ (top win).}
Here $w$ is last in the top row and $\ell$ is last in the bottom row.
Keep the top row. Remove $\ell$ from the bottom row and insert it
next to $w$ in that row.

\smallskip
\noindent\textit{Move $b$ (bottom win).}
Here $w$ is last in the bottom row and $\ell$ is last in the top row.
Keep the bottom row. Remove $\ell$ from the top row and insert it
next to $w$ in that row.

\smallskip
In either move, if $w\notin F$, insert $\ell$ immediately
\emph{after} $w$ and keep the flip set. If $w\in F$, insert $\ell$
immediately \emph{before} $w$ and reverse the sign of $\ell$.
Indeed, the returning branch with label $\ell$ traverses both old
branches, so its slope is the product of their slopes. All other
labels keep their signs. In particular, if $F=\varnothing$, every
branch of the first return preserves orientation, so $F'=\varnothing$
after either move and after every subsequent induction step.

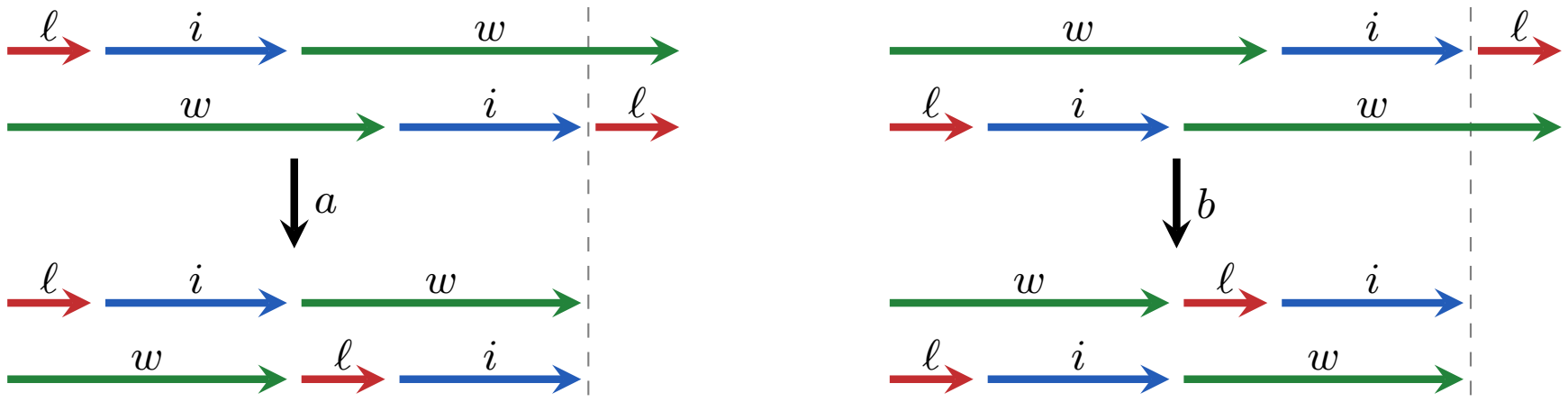
\begin{figure}[htbp]
\centering
\begin{tikzpicture}[x=0.72cm,>=stealth,font=\small]
  \begin{scope}[shift={(0,0)}]
    \draw[gray,dashed] (6,.32) -- (6,-2.61);
    \introbranch{0}{0}{1}{1}{->}{\ell}\introbranch{0}{1}{3}{2}{->}{i}\introbranch{0}{3}{7}{3}{->}{w}
    \introbranch{-.56}{0}{4}{3}{->}{w}\introbranch{-.56}{4}{6}{2}{->}{i}\introbranch{-.56}{6}{7}{1}{->}{\ell}
    \introbranch{-1.85}{0}{1}{1}{->}{\ell}\introbranch{-1.85}{1}{3}{2}{->}{i}\introbranch{-1.85}{3}{6}{3}{->}{w}
    \introbranch{-2.41}{0}{3}{3}{->}{w}\introbranch{-2.41}{3}{4}{1}{->}{\ell}\introbranch{-2.41}{4}{6}{2}{->}{i}
    \draw[black,ultra thick,->] (3,-.79) -- node[right] {$a$} (3,-1.45);
  \end{scope}
  \begin{scope}[shift={(9,0)}]
    \draw[gray,dashed] (6,.32) -- (6,-2.61);
    \introbranch{0}{0}{4}{3}{->}{w}\introbranch{0}{4}{6}{2}{->}{i}\introbranch{0}{6}{7}{1}{->}{\ell}
    \introbranch{-.56}{0}{1}{1}{->}{\ell}\introbranch{-.56}{1}{3}{2}{->}{i}\introbranch{-.56}{3}{7}{3}{->}{w}
    \introbranch{-1.85}{0}{3}{3}{->}{w}\introbranch{-1.85}{3}{4}{1}{->}{\ell}\introbranch{-1.85}{4}{6}{2}{->}{i}
    \introbranch{-2.41}{0}{1}{1}{->}{\ell}\introbranch{-2.41}{1}{3}{2}{->}{i}\introbranch{-2.41}{3}{6}{3}{->}{w}
    \draw[black,ultra thick,->] (3,-.79) -- node[right] {$b$} (3,-1.45);
  \end{scope}
\end{tikzpicture}
\caption{Rauzy induction when the winner preserves orientation
($w\notin F$). The flip set remains unchanged.}\label{fig:intro-ordinary}
\end{figure}

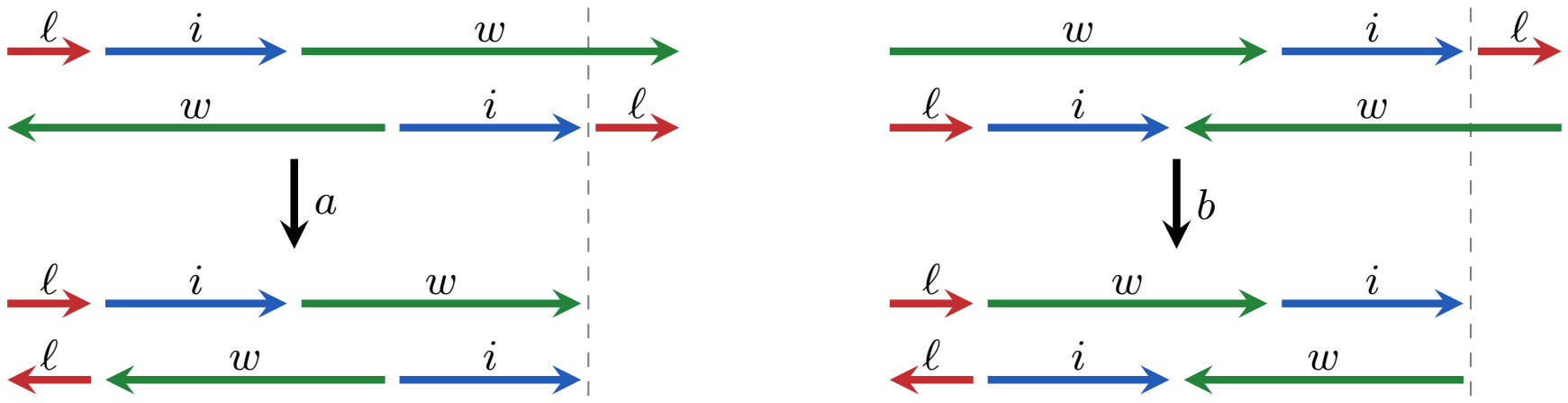
\begin{figure}[htbp]
\centering
\begin{tikzpicture}[x=0.72cm,>=stealth,font=\small]
  \begin{scope}[shift={(0,0)}]
    \draw[gray,dashed] (6,.32) -- (6,-2.61);
    \introbranch{0}{0}{1}{1}{->}{\ell}\introbranch{0}{1}{3}{2}{->}{i}\introbranch{0}{3}{7}{3}{->}{w}
    \introbranch{-.56}{0}{4}{3}{<-}{w}\introbranch{-.56}{4}{6}{2}{->}{i}\introbranch{-.56}{6}{7}{1}{->}{\ell}
    \introbranch{-1.85}{0}{1}{1}{->}{\ell}\introbranch{-1.85}{1}{3}{2}{->}{i}\introbranch{-1.85}{3}{6}{3}{->}{w}
    \introbranch{-2.41}{0}{1}{1}{<-}{\ell}\introbranch{-2.41}{1}{4}{3}{<-}{w}\introbranch{-2.41}{4}{6}{2}{->}{i}
    \draw[black,ultra thick,->] (3,-.79) -- node[right] {$a$} (3,-1.45);
  \end{scope}
  \begin{scope}[shift={(9,0)}]
    \draw[gray,dashed] (6,.32) -- (6,-2.61);
    \introbranch{0}{0}{4}{3}{->}{w}\introbranch{0}{4}{6}{2}{->}{i}\introbranch{0}{6}{7}{1}{->}{\ell}
    \introbranch{-.56}{0}{1}{1}{->}{\ell}\introbranch{-.56}{1}{3}{2}{->}{i}\introbranch{-.56}{3}{7}{3}{<-}{w}
    \introbranch{-1.85}{0}{1}{1}{->}{\ell}\introbranch{-1.85}{1}{4}{3}{->}{w}\introbranch{-1.85}{4}{6}{2}{->}{i}
    \introbranch{-2.41}{0}{1}{1}{<-}{\ell}\introbranch{-2.41}{1}{3}{2}{->}{i}\introbranch{-2.41}{3}{6}{3}{<-}{w}
    \draw[black,ultra thick,->] (3,-.79) -- node[right] {$b$} (3,-1.45);
  \end{scope}
\end{tikzpicture}
\caption{Rauzy induction when the winner reverses orientation
($w\in F$). The loser changes orientation.}\label{fig:intro-moves}
\end{figure}

Figures~\ref{fig:intro-ordinary} and~\ref{fig:intro-moves} illustrate
moves $a$ (left) and $b$ (right). In each column the upper pair of
rows shows the original transformation and the lower pair shows the
first return before rescaling. The dashed line marks the right endpoint
of the induced interval. The labels $w$ and $\ell$ denote the winner
and the loser, respectively, and $i$ denotes an unaffected interval.

\newpage
\subsection{The transition matrix of a Rauzy move}
Let $\lambda$ and $\lambda'$ be the column vectors of interval lengths
before and after one move, respectively, in the original label order
and before rescaling. If label $w$ wins over label $\ell$, then
\[
  \lambda_w=\lambda'_w+\lambda'_\ell,\qquad
  \lambda_i=\lambda'_i\quad(i\ne w).
\]
The transition matrix $B$ satisfies $\lambda=B\lambda'$, where
\[
  B_{ij}=
  \begin{cases}
    1, & i=j,\\
    1, & i=w,\ j=\ell,\\
    0, & \text{otherwise}.
  \end{cases}
\]
Thus the only nonzero entry off the diagonal is a $1$ in the
winner's row $w$ and the loser's column $\ell$.

\subsection{Notation}
The letters $a$ and $b$ denote a top and
a bottom win, respectively. We read Rauzy words from left to right.
The vector $e_i$ is the $i$th coordinate vector, $\norm{x}=\sum_i|x_i|$,
and $\norm{A}$ is the largest absolute column sum of $A$. For $A,x\ge0$
with $Ax\ne0$, write $\overline A x=Ax/\norm{Ax}$.
We write $\Delta$ for the closed simplex of nonnegative vectors of sum one.

\section{Main result}\label{sec:main-result}
\subsection{The even case and its Rauzy path}\label{subsec:even-path}
On $2n$ intervals the initial signed permutation has rows
\begin{equation}\label{initial}
\pi=\left\{\begin{array}{l}
1,2,\ldots,2n\\
4,5,\ldots,2n-1,2,1,2n,3
\end{array}\right\},
\qquad F=\{2,\ldots,2n-1\}.
\end{equation}
For an integer $t\ge0$ take the path
\begin{equation}\label{path}
\gamma_t=b^{2n-4}a^3ba
\Bigl(\prod_{r=1}^{n-3}b^{2n-2r-4}a^{2^rt}ba^2\Bigr)
b^{2^{n-2}t}ab^{2n-3}ab^{2n-3}a^{2^{n-2}t}ba^2bab .
\end{equation}
The factors are taken in increasing order of $r$. The product is empty
when $n=3$. The base word $\gamma_0$ has length $n(n+4)$. Inserting
the loops adds $(3\cdot2^{n-2}-2)t$ steps.

After the prefix $b^{2n-4}a^3ba$ the top row is
$(1,4,2,2n,2n-1,\ldots,5,3)$ and the flip set is $\{1,2\}$.
At the start of the $r$th middle block, $1\le r\le n-3$, the top row
and flip set are as above, and the bottom row is
\[
(3,\;2n-2r+2,\ldots,2n-1,\;2,2n,1,\;4,\ldots,2n-2r+1).
\]
The list between $3$ and $2$ is empty for $r=1$. The last bottom label,
$2n-2r+1$, wins the first $2n-2r-4$ moves of type $b$. These moves
insert $3$ and then the labels from $5$ through $2n-2r-1$ after the
winner in the top row, one at a time. The top row now ends in $2n-2r$.
This label is unflipped and is immediately followed by $2n-2r+1$ in
the bottom row. Thus the top win $a$ with winner $2n-2r$ and loser
$2n-2r+1$ is a loop and is repeated $2^rt$ times.

The next $b$ completes the rotation, restoring the top row with $3$
last. On the next two moves $a$, the unflipped winner $3$ moves
$2n-2r+1$ and $2n-2r$ immediately after itself in the bottom row,
in that order. The resulting bottom row is
\[
(3,\;2n-2r,\ldots,2n-1,\;2,2n,1,\;4,\ldots,2n-2r-1).
\]
For $r<n-3$ this gives the bottom row for block $r+1$. At $r=n-3$
the bottom row ends in $5$.

\begin{figure}[htbp]
\centering
\resizebox{\linewidth}{!}{%
\begin{tikzpicture}[>=stealth,semithick,state/.style={inner sep=3pt},lab/.style={inner sep=2pt,fill=white,font=\small}]
\setlength{\arraycolsep}{2.8pt}\renewcommand{\arraystretch}{1.05}
\node[state] (s0) at (0,0) {$\begin{Bmatrix}1&2&3&4&5&6&7&8\\\overline{4}&\overline{5}&\overline{6}&\overline{7}&\overline{2}&1&8&\overline{3}\end{Bmatrix}$};
\node[state] (s1) at (0,-2) {$\begin{Bmatrix}1&4&2&8&7&5&3&6\\3&\overline{2}&8&\overline{1}&4&5&6&7\end{Bmatrix}$};
\node[state] (s2) at (0,-4) {$\begin{Bmatrix}1&4&2&8&7&6&5&3\\3&6&7&\overline{2}&8&\overline{1}&4&5\end{Bmatrix}$};
\node[state] (s3) at (0,-6) {$\begin{Bmatrix}2&3&5&6&7&1&4&8\\\overline{3}&\overline{5}&\overline{6}&\overline{7}&\overline{4}&2&8&\overline{1}\end{Bmatrix}$};
\node[state] (s4) at (7.1,-6) {$\begin{Bmatrix}2&1&4&3&5&6&7&8\\\overline{3}&\overline{5}&\overline{6}&\overline{7}&\overline{1}&2&8&\overline{4}\end{Bmatrix}$};
\node[state] (s5) at (7.1,-4) {$\begin{Bmatrix}2&3&1&8&7&5&4&6\\4&\overline{1}&8&\overline{2}&3&5&6&7\end{Bmatrix}$};
\node[state] (s6) at (7.1,-2) {$\begin{Bmatrix}2&3&1&8&7&6&5&4\\4&6&7&\overline{1}&8&\overline{2}&3&5\end{Bmatrix}$};
\node[state] (s7) at (7.1,0) {$\begin{Bmatrix}1&4&5&6&7&2&3&8\\\overline{4}&\overline{5}&\overline{6}&\overline{7}&\overline{3}&1&8&\overline{2}\end{Bmatrix}$};
\draw[->] (s0.south) -- node[lab,right] {$b^{4}\,a^{3}\,b\,a\,b^{2}$} (s1.north);
\draw[->] (s1.south) -- node[lab,right] {$b\,a^{2}$} (s2.north);
\draw[->] (s2.south) -- node[lab,right] {$a\,b^{5}\,a\,b^{5}$} (s3.north);
\draw[->] (s3.east) -- node[lab,above] {$b\,a^{2}\,b\,a\,b$} (s4.west);
\draw[->] (s4.north) -- node[lab,left] {$b^{4}\,a^{3}\,b\,a\,b^{2}$} (s5.south);
\draw[->] (s5.north) -- node[lab,left] {$b\,a^{2}$} (s6.south);
\draw[->] (s6.north) -- node[lab,left] {$a\,b^{5}\,a\,b^{5}$} (s7.south);
\draw[->] (s7.west) -- node[lab,above] {$b\,a^{2}\,b\,a\,b$} (s0.east);
\path[->] (s1) edge[loop left,min distance=7mm,looseness=5] node[lab,left] {$a^{2t}$} (s1);
\path[->] (s2) edge[loop left,min distance=7mm,looseness=5] node[lab,left] {$b^{4t}$} (s2);
\path[->] (s3) edge[loop left,min distance=7mm,looseness=5] node[lab,left] {$a^{4t}$} (s3);
\path[->] (s5) edge[loop right,min distance=7mm,looseness=5] node[lab,right] {$a^{2t'}$} (s5);
\path[->] (s6) edge[loop right,min distance=7mm,looseness=5] node[lab,right] {$b^{4t'}$} (s6);
\path[->] (s7) edge[loop right,min distance=7mm,looseness=5] node[lab,right] {$a^{4t'}$} (s7);
\node[above=2pt] at (s0.north) {$\pi_0$};
\node[below=2pt] at (s4.south) {$\kappa(\pi_0)$};
\end{tikzpicture}}
\caption{First return to the initial labelled permutation for eight
intervals.}
\label{fig:path}
\end{figure}
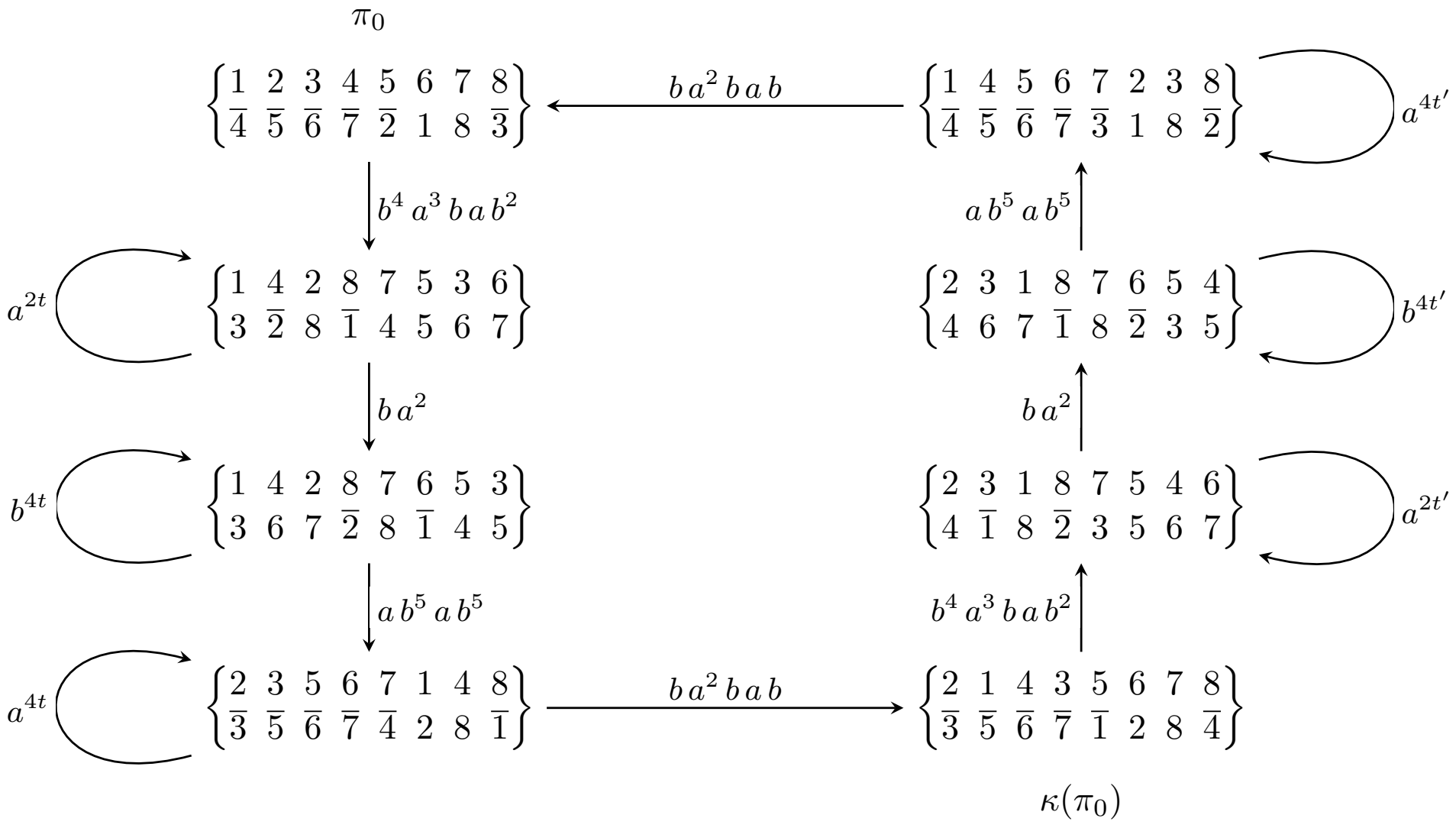

At the end of the middle blocks the unflipped bottom winner $5$
immediately precedes the loser $3$ in the top row. This gives the
loop $b^{2^{n-2}t}$. After $ab^{2n-3}ab^{2n-3}$ the top winner $2n$
is unflipped and immediately precedes the bottom loser $1$ in the bottom
row. This gives the last loop $a^{2^{n-2}t}$. The six final arrows
$ba^2bab$ give the rows
\[
(2,1,4,3,5,\ldots,2n),\qquad
(3,5,\ldots,2n-1,1,2,2n,4)
\]
and flip set $\{1,3,4,\ldots,2n-1\}$. Thus the endpoint is
$\kappa(\pi,F)$ for $\kappa=(1\,2)(3\,4)$. Rauzy steps commute with
renaming the letters. Starting from this endpoint, a second pass
therefore gives $\kappa^2(\pi,F)=(\pi,F)$ in the original labels.
Figure~\ref{fig:path} shows the path up to this return.

Every proper bottom prefix in \eqref{initial} contains a label
larger than its length, so the initial and final permutations are
irreducible. A common proper prefix of the two rows persists under
any subsequent right Rauzy move. Hence all intermediate permutations
are irreducible as well. Every label loses in the prefix. The base
word has winners $1,2,3,4,7,9,\ldots,2n-1$, and for $t>0$ the
three types of loops supply the remaining winners $6,8,\ldots,2n-2$,
$5$ and $2n$.

\subsection{The transition matrix}\label{subsec:matrix}
Let $\Theta(t)$ be the one-pass transition matrix with columns in the
order of the final top row. Thus the $i$th column counts visits made
by the $i$th induced interval from the left. With this convention
$\Theta(t)\Theta(t')$ is the transition matrix of the labelled closed
path $\gamma_t\gamma_{t'}$. Each $\Theta(t)$ is invertible, being
a product of elementary column additions and a permutation matrix.

Write $C=\Theta(0)$. To describe what is added to $C$, let $u_r$ be
the winner's column just before the $r$th loop of the base word. For
the first $n-2$ winners these columns have the common part
\[
h_r=2^{r-1}e_3+\sum_{j=1}^{r-1}2^{r-j-1}e_{2n-2j+1}.
\]
Their remaining entry is the winner's own label. Thus
\begin{equation}\label{factors}
\begin{aligned}
u_r&=h_r+e_{2n-2r} &&(1\le r\le n-3),\\
u_{n-2}&=h_{n-2}+e_5, & u_{n-1}&=e_2+e_3+2e_4+e_{2n}.
\end{aligned}
\end{equation}
Indeed, immediately after the prefix the columns with labels
$5,\ldots,2n-1$ are $e_3+e_j$. In the $r$th middle block of the base
word, the bottom winner $2n-2r+1$ has column $h_r+e_{2n-2r+1}$.
The rotation adds this column to each inner column still to be
processed, so $h_{r+1}=2h_r+e_{2n-2r+1}$. At the last loop, column
$2n$ is the sum of $e_{2n}+e_3+e_4$ from the prefix and $e_2+e_4$
from the final rotations.

Each extra turn adds the winner's column to the loser's column. Following
the latter through the remaining arrows gives the following contributions
in the final column order.\footnote{For explicit transition matrices
on six, eight and ten intervals, computational checks and a visualization
of the Rauzy path, see the
\href{https://github.com/Kobzetsu/family-2n-checks}{companion GitHub repository}.}
\[
\begin{array}{c|c|c}
\text{loop index}&\text{columns receiving the addition}&\text{addition to each}\\ \hline
1\le r\le n-3 & 2n-2r,\ 2n-2r+1 & 2^rt\,u_r\\
n-2 &4,\ 5 &2^{n-2}t\,u_{n-2}\\
n-1 &1,\ 2,\ 2n &2^{n-2}t\,u_{n-1}
\end{array}
\]
The $r$th middle loop adds $2^rt\,u_r$ to column $2n-2r+1$. On the
following $b$, that label wins against $2n-2r$, so the addition passes
to column $2n-2r$ as well. These two columns carry the complete
contribution of the loop. The penultimate contribution ends in
labelled columns $3,5$, which occupy positions
$4,5$ after the pass. At the last loop the loser is $1$. The final
six arrows carry its contribution to positions $1,2,2n$.
No later loop uses an affected column as its winner, so the additions
in the table can be made independently. In particular,
\begin{equation}\label{affine-matrix}
\Theta(t)=C+tD ,
\end{equation}
where the table with $t=1$ specifies every nonzero column of $D$.
Column $3$ of $D$ is zero. In particular, for $2n=8$ the first
loop adds $2t(e_3+e_6)$ to columns $6$ and $7$.

We use the following sequence throughout the even construction:
\begin{equation}\label{parameters}
t_1\ge2\norm{C},\qquad t_{j+1}=(4\norm{D}+2)t_j,\qquad
P_m=\Theta(t_1)\cdots\Theta(t_m),\qquad P_0=I.
\end{equation}
The first parameter is an integer.

\subsection{Estimates for the visiting frequencies}\label{subsec:frequencies}
After $m$ passes the $k$th return tower visits the initial interval
$I_j$ exactly $(P_m)_{j,k}$ times. The proportion of visits to $I_j$ is
\[
 (\overline{P_m}e_k)_j=\frac{(P_m)_{j,k}}{\sum_{a=1}^{2n}(P_m)_{a,k}} .
\]
We estimate the limits of these proportions for the following columns
of $P_m$, one from each group in the table:
\begin{equation}\label{representative-labels}
i_r=2n-2r\quad(1\le r\le n-3),\qquad i_{n-2}=5,\qquad i_{n-1}=2n .
\end{equation}
For example, on eight intervals the chosen columns are $6,5,8$, in this order.
The coordinate with label $i_r$ in $u_r$ equals one, and the same
coordinate in every earlier $u_s$, $s<r$, is zero.

\begin{lemma}\label{direct-estimates}
For every integer $h\ge 1$, the normalized columns of $D^h$ satisfy
\begin{align*}
  \bigl(\overline{D^h}e_{i_r}\bigr)_{i_r} \ge \frac{1}{2^n+1}
    && (1\le r\le n-1),\\
  \bigl(\overline{D^h}e_{i_s}\bigr)_{i_r} = 0
    && (1\le s<r\le n-1).
\end{align*}
\end{lemma}
\begin{proof}
After one multiplication the column is a positive multiple of $u_r$.
For every further multiplication, write the current column as
$\sum_{j=1}^{n-1} b_j u_j$. To find its new coefficients $b'_j$, add the
entries in the column positions on the corresponding line of the table
and multiply by the number of turns at $t=1$. By \eqref{factors} this gives
\begin{equation}\label{recursion}
\begin{aligned}
b'_i&=2^i b_i+\sum_{j=i+1}^{n-2}2^{j-1}b_j &&(1\le i\le n-3),\\
b'_{n-2}&=2^{n-2}b_{n-2}+2^{n-1}b_{n-1},\\
b'_{n-1}&=2^{n-1}b_{n-1}.
\end{aligned}
\end{equation}

Suppose first that $r<n-1$. All $b_i$ with $i>r$ stay zero and
$b'_r=2^r b_r$.\\ Initially $b_i=0$ for $i<r$. If $b_i\le b_r$ for all
$i<r$, then
\[
 b'_i\le\left(2^i+\sum_{j=i+1}^r2^{j-1}\right)b_r=2^r b_r=b'_r.
\]
This proves $b_i\le b_r$ at every step. 
Write $D^h e_{i_r}=\sum_{i=1}^r b_i u_i$. Since all entries of the                            
$u_i$ are nonnegative, the norm of the column is the sum of the
contributions $b_i\norm{u_i}$. Using $\norm{u_i}=2^i$ and           
$b_i\le b_r$ for $1\le i\le r$, we obtain    
\[  
\norm{D^h e_{i_r}}
=\sum_{i=1}^r b_i\norm{u_i}                  
  =\sum_{i=1}^r 2^i b_i                   
  \le b_r\sum_{i=1}^r 2^i                          
  =(2^{r+1}-2)b_r.                              
  \]                                            
The $i_r$-coordinate of $D^h e_{i_r}$ is $b_r$, since $(u_r)_{i_r}=1$ and $(u_i)_{i_r}=0$ for $i<r$.  
For each $s$ with $r<s\le n-1$, the $i_s$-coordinate of this
column is zero, since $(u_i)_{i_s}=0$ for all $1\le i\le r$.

For $r=n-1$ we prove $b_i\le2b_{n-1}$ for all $i<n-1$. Initially
these coefficients vanish. Under the induction hypothesis the first
line of \eqref{recursion} gives $b'_i\le2\cdot2^{n-2}b_{n-1}$, and
the penultimate line gives $b'_{n-2}\le 2\cdot2^{n-1}b_{n-1}=2b'_{n-1}$.
The coordinate of $D^h e_{2n}$ in row $2n$ is $b_{n-1}$, since $(u_{n-1})_{2n}=1$ and $(u_i)_{2n}=0$ for every $i<n-1$.\\ Its column has norm at most
\[
 \left(2\sum_{i=1}^{n-2}2^i+\norm{u_{n-1}}\right)b_{n-1}
 =(2^n+1)b_{n-1},
\]
since $\norm{u_{n-1}}=5$. In both cases, dividing by the column norms gives
\[
(\overline{D^h}e_{i_r})_{i_r}
=\frac{b_r}{\norm{D^h e_{i_r}}}\ge\frac{1}{2^n+1},
\qquad
(\overline{D^h}e_{i_s})_{i_r}=0\quad(s<r).
\]
\end{proof}

\subsubsection{Passing to the return towers}
We record the bounds used to compare $P_m$ with $D^m$.
Since $D$ is nonnegative, $\norm{D}$ is its largest column sum.
For $1\le r\le n-2$, the $r$th group has columns $2^r u_r$ with sum
$2^r\norm{u_r}=2^{2r}$. The largest of these sums is $2^{2n-4}$,
attained at $r=n-2$. In the last group, each column is
$2^{n-2}u_{n-1}$ with sum $2^{n-2}\norm{u_{n-1}}=5\cdot2^{n-2}$.
Column $3$ has sum zero. Taking the largest column sum gives
\[
 \norm{D}=\max\{2^{2n-4},\,5\cdot2^{n-2}\}.
\]
For $C$ the column sums in positions $1,2,3,4,5,2n$ are, respectively,\\
$12,17,10,2^{n-2}+4,2^{n-1}+4,12$. The remaining sums in positions
$2l$ and $2l+1$, $3\le l\le n-1$, are $2^{n+2-l}+4$ and
$3\cdot2^{n-l}+4$. These follow by starting all heights at one and
adding the winner's height to the loser's at each base arrow. After
the prefix the inner heights are two. Each middle rotation doubles the
unprocessed inner heights, while the final $a^2$ in that block leaves
the two processed heights at $3\cdot2^r$ and $2^{r+2}$ before the
final part of the pass. Thus $\norm{C}=\max\{17,2^{n-1}+4\}$.

The upper bound on $\norm{Cx}$ controls the term removed when
replacing $\Theta(t)x$ by $tDx$. The lower bound on $\norm{tDx}$
controls the denominator in the normalization.

\begin{lemma}[Bounds before normalization]\label{single-factor-bounds}
Let $x\in\Delta$ be a vector $e_i$ with $i\ne3$, or a normalized
nonzero image of a nonnegative vector under $D$ or $\Theta(s)$ for
some integer $s\ge0$. Then for every $t\ge0$,
\[
 \norm{Cx}\le\norm{C},\qquad \norm{tDx}\ge t.
\]
In particular, $x=\overline C e_3$ is covered by taking $s=0$.
\end{lemma}
\begin{proof}
Since $\norm{x}=1$, we have $\norm{Cx}\le\norm{C}\norm{x}=\norm{C}$.
For $x=e_i$ with $i\ne3$, the column $De_i$ has positive integer sum,
so $\norm{Dx}\ge1$.

For $y\ge0$, the vector $Dy$ is a nonnegative linear combination of
the $u_r$.\\ By \eqref{recursion}, $Du_r\ge2u_r$ entrywise, so
$D^2y\ge2Dy$.\\ If $x=\overline D y$, this gives
$\norm{Dx}=\norm{D^2y}/\norm{Dy}\ge2$.

The first two rows of $C$ are $(2,2,1,\ldots,1)$ and
$(3,5,3,1,\ldots,1,3)$, so $$(Cy)_1+(Cy)_2\ge2\norm{y}.$$
Columns $1,2$ of $D$ each have sum $5\cdot2^{n-2}$. Their
contribution alone gives
\[
 \norm{DCy}\ge5\cdot2^{n-2}\bigl((Cy)_1+(Cy)_2\bigr)
 \ge5\cdot2^{n-1}\norm{y}\ge\norm{Cy},
\]
where the last inequality uses $\norm{C}\le5\cdot2^{n-1}$.
If $x=\overline{\Theta(s)}y$, all terms are nonnegative, so
\[
 \norm{Dx}
 =\frac{\norm{DCy}+s\norm{D^2y}}{\norm{Cy}+s\norm{Dy}}
 \ge\frac{\norm{Cy}+2s\norm{Dy}}{\norm{Cy}+s\norm{Dy}}
 \ge1.
\]
Thus $\norm{Dx}\ge1$ in each case, giving $\norm{tDx}\ge t$.
\end{proof}

\begin{lemma}\label{replace}
Let $x$ be any of $e_i$, $i\ne3$, or $\overline C e_3$. For $m>M\ge0$,
\[
 \norm{\overline{P_m}x-\overline{P_M D^{m-M}}x}
 \le \frac{4\norm{C}}{t_1}\,2^{-M}.
\]
The same statement holds for a tail starting at $t_{k+1}$, with $t_1$
replaced by $t_{k+1}$ and the indices counted from that tail.
\end{lemma}

\begin{proof}
For nonzero nonnegative vectors $v,w$, normalization gives
\[
 \left\|\frac{v}{\norm{v}}-\frac{w}{\norm{w}}\right\|_1
 \le\frac{2\norm{v-w}}{\norm{v}} .
\]
Take $t\ge2\norm{C}$ and inputs $x,y$ as in
Lemma~\ref{single-factor-bounds}. Since $Cx$ and $tDx$ are
nonnegative, $\norm{\Theta(t)x}\ge\norm{tDx}\ge t$.

First take $v=\Theta(t)x$ and $w=tDx$. Normalizing $w$ gives
$\overline D x$ because $t>0$. The normalization inequality
and Lemma~\ref{single-factor-bounds} yield
\[
\begin{aligned}
 \norm{\overline{\Theta(t)}x-\overline D x}
 &\le \frac{2\norm{\Theta(t)x-tDx}}{\norm{\Theta(t)x}}
 =\frac{2\norm{Cx}}{\norm{\Theta(t)x}}\\
 &\le\frac{2\norm{C}}{\norm{\Theta(t)x}} \le\frac{2\norm{C}}{t}.
\end{aligned}
\]

Next take $v=\Theta(t)x$ and $w=\Theta(t)y$.\\ Then
$v-w=\Theta(t)(x-y)$ and $\norm{\Theta(t)}\le\norm{C}+t\norm{D}$, so
\[
\begin{aligned}
 \norm{\overline{\Theta(t)}x-\overline{\Theta(t)}y}
 &\le\frac{2\norm{\Theta(t)(x-y)}}{\norm{\Theta(t)x}}
 \le\frac{2\norm{\Theta(t)}}{t}\norm{x-y}\\
 &\le\left(2\norm{D}+\frac{2\norm{C}}{t}\right)\norm{x-y}
 \le(2\norm{D}+1)\norm{x-y}.
\end{aligned}
\]
The last step uses $t\ge2\norm{C}$, which holds for each $t_j$
by \eqref{parameters}.

For each replacement $j=m,m-1,\ldots,M+1$, put $z=\overline{D^{m-j}}x$.
The input $z$ and the normalized images are covered by
Lemma~\ref{single-factor-bounds}. The $j-1$ factors on the left give
\[
\begin{aligned}
 \norm{\overline{P_j D^{m-j}}x-\overline{P_{j-1} D^{m-j+1}}x}
 &\le(2\norm{D}+1)^{j-1}\norm{\overline{\Theta(t_j)}z-\overline D z}\\
 &\le(2\norm{D}+1)^{j-1}\frac{2\norm{C}}{t_j}
 =\frac{2\norm{C}}{t_1}\,2^{-(j-1)} .
\end{aligned}
\]
The equality uses $t_j=t_1[2(2\norm{D}+1)]^{j-1}$ from
\eqref{parameters}. The triangle inequality gives
\[
 \norm{\overline{P_m}x-\overline{P_M D^{m-M}}x}
 \le\frac{2\norm{C}}{t_1}\sum_{j=M+1}^{m}2^{-(j-1)}
 \le\frac{4\norm{C}}{t_1}\,2^{-M}.
\]
For a tail the same calculation starts with $t_{k+1}$.
\end{proof}
\subsubsection{The limiting distributions}
We use the column groups
\[
\{2n-2r,2n-2r+1\}\ (1\le r\le n-3),\qquad
\{4,5\},\qquad \{1,2,3,2n\},
\]
in this order, with representatives $i_r$ from
\eqref{representative-labels}.

\begin{lemma}[Model column limits]\label{model-limits}
For each $1\le r\le n-1$, there exists a vector $y_r\in\Delta$ such that
\[
  \lim_{h\to\infty}\frac{D^h e_{i_r}}{\norm{D^h e_{i_r}}}=y_r.
\]
For every label $i\ne3$ in the same group $r$,
\[
  \lim_{h\to\infty}\frac{D^h e_i}{\norm{D^h e_i}}=y_r.
\]
For label $3$, the initial vector is $\overline C e_3$, and
\[
  \lim_{h\to\infty}\overline{D^h}(\overline C e_3)
  =\lim_{h\to\infty}\frac{D^h C e_3}{\norm{D^h C e_3}}=y_{n-1}.
\]
\end{lemma}
\begin{proof}
By \eqref{recursion}, $Du_r$ is $2^r u_r$ plus a nonnegative
combination of $u_1,\ldots,u_{r-1}$.\\ $D^h$ has nonnegative
entries, applying it to $Du_r\ge 2^r u_r$ gives
$D^{h+1}u_r\ge 2^r D^h u_r$ entrywise. After division by $2^{r(h+1)}$,
each coordinate has a nonnegative increment from step $h$ to step $h+1$,
\[
 2^{-r(h+1)}D^{h+1}u_r-2^{-rh}D^h u_r
 =2^{-r(h+1)}D^h(Du_r-2^r u_r)\ge0.
\]
In $D^h u_r$ the coefficient of $u_r$ is $2^{rh}$.
Since $(u_r)_{i_r}=1$ and $(u_j)_{i_r}=0$ for $j<r$, we have
$(D^h u_r)_{i_r}=2^{rh}$. Taking the factor $2^{-rh}$ outside
the norm gives
\[
 \frac{1}{\norm{2^{-rh}D^h u_r}}
 =\frac{2^{rh}}{\norm{D^h u_r}}
 =\frac{(D^h u_r)_{i_r}}{\norm{D^h u_r}}
 =(\overline{D^h}u_r)_{i_r}.
\]
The column table gives $De_{i_r}=a u_r$, where $a=2^r$ for
$r\le n-2$ and $a=2^{n-2}$ for $r=n-1$. Applying $D^h$ gives
$D^{h+1}e_{i_r}=aD^h u_r$. Cancelling the positive factor $a$ in
the normalized coordinate gives
\[
 (\overline{D^{h+1}}e_{i_r})_{i_r}
 =\frac{a(D^h u_r)_{i_r}}{a\norm{D^h u_r}}
 =(\overline{D^h}u_r)_{i_r}.
\]
For $h\ge0$, Lemma~\ref{direct-estimates} at exponent $h+1$ bounds
this coordinate below by $1/(2^n+1)$. Thus
$1/\norm{2^{-rh}D^h u_r}\ge 1/(2^n+1)$, or equivalently
$\norm{2^{-rh}D^h u_r}\le 2^n+1$.
Each coordinate of $2^{-rh}D^h u_r$ is nondecreasing and bounded, so
the vector converges. Its limit has $i_r$ coordinate one. Denote its
normalization by $y_r$. For each $i\ne3$ in group $r$, the column
table gives $De_i=a u_r$ with $a>0$. After $h$ further multiplications,
the factor $a$ cancels upon normalization, giving
\[
 \overline{D^{h+1}}e_i
 =\frac{aD^h u_r}{a\norm{D^h u_r}}
 =\overline{D^h}u_r\longrightarrow y_r.
\]

For column $3$ we use $\Theta(t)e_3=Ce_3$. Write
$DCe_3=\sum_{j=1}^{n-1} b_j u_j$. All $b_j$ are nonnegative, and
$b_{n-1}>0$ since $(Ce_3)_1>0$ and $De_1=2^{n-2}u_{n-1}$.
For $j<n-1$, the bound above with $r=j$ gives
$\norm{D^h u_j}/2^{jh}\le 2^n+1$. Comparing this scale with
that of the last group gives
\[
 0\le\frac{\norm{D^h u_j}}{2^{(n-1)h}}
 =\frac{\norm{D^h u_j}}{2^{jh}}
   \left(\frac{2^j}{2^{n-1}}\right)^h
 \le (2^n+1)\left(\frac{1}{2^{n-1-j}}\right)^h .
\]
Since $n-1-j\ge1$, the last expression is at most $(2^n+1)2^{-h}$
and tends to zero.
Since the $b_j$ are fixed, the finite sum
$\sum_{j=1}^{n-2} b_j\,2^{-(n-1)h}D^h u_j$ also tends to zero.
The remaining term $b_{n-1}\,2^{-(n-1)h}D^h u_{n-1}$ converges
by the first part of the proof and has coordinate $b_{n-1}>0$ in
row $2n$ for every $h$. Its limit therefore gives the limit of
$2^{-(n-1)h}D^h(DCe_3)$, and normalizing yields
$\overline{D^{h+1}}(\overline C e_3)=\overline{D^h}(DCe_3)\to y_{n-1}$.
\end{proof}

\begin{lemma}[Limits of the columns of $P_m$]\label{group-limits}
For the sequence \eqref{parameters}, all normalized columns
$\overline{P_m}e_i$ in group $r$ converge to a common $v_r\in\Delta$.
\end{lemma}
\begin{proof}
Fix $M$. For $i\ne3$ in group $r$, the column table gives
$De_i=De_{i_r}$. Hence, for $m>M$, Lemma~\ref{model-limits} gives
\[
 \overline{P_M D^{m-M}}e_i
 =\overline{P_M}\bigl(\overline{D^{m-M}}e_{i_r}\bigr)
 \longrightarrow \overline{P_M}y_r.
\]
Here the normalized action of $P_M$ is continuous on $\Delta$ since
$P_M$ is invertible.\\ By Lemma~\ref{replace}, every subsequential limit
of $\overline{P_m}e_i$ is within $(4\norm{C}/t_1)2^{-M}$ of
$\overline{P_M}y_r$. For $i=3$, apply the same argument to
$\overline{P_m}e_3=\overline{P_{m-1}}(\overline C e_3)$ with
$m-1>M$, using $r=n-1$.

For any two subsequential limits $v,w$ in group $r$ and every $M\ge0$,
the triangle inequality gives
\[
 \norm{v-w}\le\norm{v-\overline{P_M}y_r}+\norm{w-\overline{P_M}y_r}
 \le 2\cdot\frac{4\norm{C}}{t_1}2^{-M}
 =\frac{8\norm{C}}{t_1}2^{-M}.
\]
Letting $M\to\infty$ makes them equal. Compactness of $\Delta$
now gives the stated convergence.
\end{proof}

\begin{lemma}[Frequencies on an induced interval]\label{tail-limits}
Fix $k\ge0$. For $m\ge1$, let $Q_m^{(k)}$ be the product of the
next $m$ factors after the first $k$ passes. For $1\le r\le n-1$, put
\[
 Q_m^{(k)}=\Theta(t_{k+1})\cdots\Theta(t_{k+m}),\qquad
 v_r^{(k)}=\lim_{m\to\infty}
 \frac{Q_m^{(k)}e_{i_r}}{\norm{Q_m^{(k)}e_{i_r}}}.
\]
In particular, $Q_m^{(0)}=P_m$ and $v_r^{(0)}=v_r$.
With $c=1/(2^n+1)$ and $\varepsilon_k=4\norm{C}/t_{k+1}$ we have
\begin{equation}\label{column-limits}
 v_r=\overline{P_k}v_r^{(k)},\qquad
 (v_r^{(k)})_{i_r}\ge c-\varepsilon_k,\qquad
 (v_s^{(k)})_{i_r}\le\varepsilon_k\quad(s<r).
\end{equation}
\end{lemma}
\begin{proof}
The sequence starting at $t_{k+1}$ satisfies \eqref{parameters},
so the limit defining $v_r^{(k)}$ exists by Lemma~\ref{group-limits}.
The first $k$ factors form $P_k=\Theta(t_1)\cdots\Theta(t_k)$,
with $P_0=I$. Since $P_{k+m}=P_k Q_m^{(k)}$, dividing both
numerator and denominator by $\norm{Q_m^{(k)}e_{i_r}}$ gives
\[
 \overline{P_{k+m}}e_{i_r}
 =\frac{P_k Q_m^{(k)}e_{i_r}}{\norm{P_k Q_m^{(k)}e_{i_r}}}
 =\frac{P_k(\overline{Q_m^{(k)}}e_{i_r})}
        {\norm{P_k(\overline{Q_m^{(k)}}e_{i_r})}}.
\]
Let $m\to\infty$ with $k$ fixed. The denominator on the right tends
to $\norm{P_k v_r^{(k)}}>0$ by invertibility of $P_k$. Thus
\[
 v_r=\lim_{m\to\infty}\overline{P_{k+m}}e_{i_r}
 =\frac{P_k v_r^{(k)}}{\norm{P_k v_r^{(k)}}}
 =\overline{P_k}v_r^{(k)}.
\]

Apply Lemma~\ref{replace} to the shifted sequence with $M=0$.
Its first parameter is $t_{k+1}$, so for every $m\ge1$ and every
pair of representatives $i_r,i_s$,
\[
 \left|(\overline{Q_m^{(k)}}e_{i_s})_{i_r}
       -(\overline{D^m}e_{i_s})_{i_r}\right|
 \le\norm{\overline{Q_m^{(k)}}e_{i_s}-\overline{D^m}e_{i_s}}
 \le\frac{4\norm{C}}{t_{k+1}}=\varepsilon_k .
\]
In row $i_r$, Lemma~\ref{direct-estimates} gives a model coordinate
at least $c$ in column $i_r$ and zero in column $i_s$ for $s<r$.
Subtracting or adding the coordinate error accordingly yields
\[
\begin{aligned}
 (\overline{Q_m^{(k)}}e_{i_r})_{i_r}
 &\ge(\overline{D^m}e_{i_r})_{i_r}-\varepsilon_k
 \ge c-\varepsilon_k,\\
 (\overline{Q_m^{(k)}}e_{i_s})_{i_r}
 &\le(\overline{D^m}e_{i_s})_{i_r}+\varepsilon_k
 =\varepsilon_k \qquad(s<r).
\end{aligned}
\]
The bounds hold for every $m$ with the same $\varepsilon_k$.
Taking $m\to\infty$ gives \eqref{column-limits} on the induced interval.
\end{proof}

\subsubsection{Invariant measures for the even example}
Four passes return to the initial labelled permutation. Write $j\to i$
when $(C+D)_{ij}>0$. Every label reaches $1$ in one step. From $1$ we
reach $2,3,4,2n$ directly, each odd label $5,7,\ldots,2n-1$ via $4$,
and each remaining even label $i$ along $1\to4\to i+1\to i$.
The loop $1\to1$ extends these paths to exactly four steps between
any pair of labels. Thus $(C+D)^4>0$, and each four-pass product
dominates it entrywise since $t_j\ge1$.

As in M.~Keane's construction \cite[Section~1, pp.~191--192]{Keane1977},
the nested compact sets $\overline{P_m}\Delta$ have nonempty intersection
$K$. Write $\Delta^\circ$ for the vectors in $\Delta$ with all entries
positive. The next four factors map $\Delta$ projectively into
$\Delta^\circ$, so we obtain $\overline{P_{m+4}}\Delta\subset\overline{P_m}\Delta^\circ$.
Thus each vector in $K$ has positive induced lengths at every pass.
By nesting, the ends of passes give the same normalized cone as all
Rauzy steps.

C.~Gutierrez et al.~\cite{GLMPZ} describe the cone $C(\gamma)$ of an
infinite Rauzy path $\gamma$ of irreducible signed permutations.
A positive length vector belongs to $C(\gamma)$ precisely when its
FIET follows $\gamma$ under induction, and such a FIET is minimal.
They also identify $C(\gamma)$ linearly with the cone of invariant
measures that give positive mass to every open interval.

For our path, irreducibility was verified after \eqref{path}, and
$K$ is the section of $C(\gamma)$ with coordinate sum one. Fix the
minimal FIET $T$ realized by any length vector in $K$. By minimality
every invariant probability of $T$ has full support. The normalized
cone correspondence therefore gives a bijection from these probabilities
onto $K$.
The column limits $v_r$ in Lemma~\ref{group-limits} belong to $K$ by nestedness. For IETs, the same description of measures by normalized
column limits is used in \cite{Kobzev2026}.
Let $\mu_r$ be the invariant probability with mass vector $v_r$.
For each initial interval $I_j$ we have
\begin{equation}\label{interval-column-limit}
 \mu_r(I_j)=(v_r)_j=\lim_{m\to\infty}
 \frac{(P_m)_{j,i_r}}{\sum_{a=1}^{2n}(P_m)_{a,i_r}} .
\end{equation}

The initial FIET is proper. Two adjacent branches of opposite slope
have distinct one-sided limits at their common endpoint, since these
limits are both left endpoints or both right endpoints of distinct image
intervals. Two adjacent negative branches could meet continuously only
if their images were adjacent in reverse order. No consecutive pair of
negative labels in \eqref{initial} occurs in that order.

For the next two lemmas take $t_1\ge2^{n+5}\norm{C}$, so that
$\varepsilon_0=4\norm{C}/t_1\le 2^{-n-3}$.

\begin{lemma}[Lower bound for column $i_r$]\label{frequencies}
For every $1\le r\le n-1$,
\[
 \lim_{m\to\infty}
 \frac{(P_m)_{i_r,i_r}}{\sum_{a=1}^{2n}(P_m)_{a,i_r}}
 =\mu_r(I_{i_r})\ge\frac{3}{2^{n+3}} .
\]
\end{lemma}
\begin{proof}
By \eqref{interval-column-limit} and Lemma~\ref{tail-limits} at $k=0$,
\[
 \mu_r(I_{i_r})=(v_r)_{i_r}
 \ge \frac{1}{2^n+1}-\frac{1}{2^{n+3}}
 \ge \frac{1}{2^{n+1}}-\frac{1}{2^{n+3}}
 =\frac{3}{2^{n+3}} .
\]
\end{proof}

\begin{lemma}[Upper bound for column $i_s$]\label{frequencies-upper}
For every $1\le s<r\le n-1$,
\[
 \lim_{m\to\infty}
 \frac{(P_m)_{i_r,i_s}}{\sum_{a=1}^{2n}(P_m)_{a,i_s}}
 =\mu_s(I_{i_r})\le\frac{1}{2^{n+3}} .
\]
\end{lemma}
\begin{proof}
For $s<r$, \eqref{interval-column-limit} and Lemma~\ref{tail-limits}
at $k=0$ give $\mu_s(I_{i_r})=(v_s)_{i_r}\le\varepsilon_0\le2^{-n-3}$.
\end{proof}

For $s<r$, Lemmas~\ref{frequencies} and~\ref{frequencies-upper} give
\[
 \mu_s(I\setminus I_{i_r})+\mu_r(I_{i_r})
 =1-\mu_s(I_{i_r})+\mu_r(I_{i_r})
 \ge 1+\frac{2}{2^{n+3}}>1.
\]
If $\mu_s=\mu_r$, the left-hand side equals $\mu_r(I)=1$.

\subsection{Ergodicity and the exact count}\label{subsec:count}
Take any $t_1$ satisfying \eqref{parameters}. Following
M.~Keane~\cite[Theorem~7, pp.~195--196]{Keane1977}, we group the towers.
For any invariant probability $\mu$, let $a_i^{(m)}$ be the
$\mu$-mass of tower $i$ at level $m$. The towers cover the interval
up to endpoints of measure zero, so their masses sum to one.
All levels of a tower have equal mass, and column $i$ counts its
visits to the original intervals. Hence
\[
 \bigl(\mu(I_j)\bigr)_{j=1}^{2n}
 =\sum_{i=1}^{2n} a_i^{(m)}\,\overline{P_m}e_i .
\]
Choose a subsequence along which all the weights converge.
By Lemma~\ref{group-limits}, the columns in group $r$ tend to $v_r$.
Summing the limiting weights in each group gives a convex combination
of $v_1,\ldots,v_{n-1}$. Since the initial masses determine the measure,
every invariant probability is a convex combination of $\mu_1,\ldots,\mu_{n-1}$.

It remains to show that each $\mu_r$ is an extreme point. Suppose
$v_r$ were a convex combination of the other mass vectors. Applying
$P_k^{-1}$ and normalizing would give, for every $k$,
\[
 v_r^{(k)}=\sum_{s\ne r}a_s v_s^{(k)},\qquad
 a_s\ge0,\quad\sum_{s\ne r}a_s=1.
\]
Indeed, \eqref{column-limits} gives
$P_k^{-1}v_s=v_s^{(k)}/\norm{P_k v_s^{(k)}}$, so each coefficient
is rescaled by a positive factor. The weights $a_s$ may depend on $k$.
Take $k$ large enough that $\varepsilon_k<c$. For each $s>r$,
comparing coordinate $i_s$ in this combination gives
\[
 a_s(c-\varepsilon_k)\le a_s(v_s^{(k)})_{i_s}
 \le (v_r^{(k)})_{i_s}\le\varepsilon_k.
\]
Now consider coordinate $i_r$. Each earlier vector has mass at most
$\varepsilon_k$ there, and each later one has mass at most one. Thus
\[
\begin{aligned}
 c-\varepsilon_k
 &\le (v_r^{(k)})_{i_r}
 \le \varepsilon_k\sum_{s<r}a_s+\sum_{s>r}a_s\\
 &\le \varepsilon_k+(n-1-r)\frac{\varepsilon_k}{c-\varepsilon_k}.
\end{aligned}
\]
As $k\to\infty$, the left-hand side tends to $c>0$ and the
right-hand side tends to zero. Thus $\mu_1,\ldots,\mu_{n-1}$ are
the distinct vertices of the set of invariant probabilities.
Ergodicity is equivalent to being an extreme point of this set,
which proves the even case of Theorem~\ref{main}.
The ergodic theorem identifies their interval masses with the visiting
frequencies for almost every orbit of the corresponding measure.

\subsection{The odd case}\label{sec:odd}
Start with any of the even examples and write $\lambda_i=|I_i|$,
with $\sum_i\lambda_i=1$. Choose $0<\delta<\min(\lambda_3,\lambda_{2n})$
so that $c=1-\delta$ lies outside all one-sided forward and backward
orbits of the original endpoints. This excludes only countably many
choices. Let $J=(0,c)$ and take the first return of $T$ to $J$.

The removed interval $(c,1)$ lies in $I_{2n}$, where $T(x)=x-\lambda_3$.
Its preimage is the first piece of $I_3$, of length $\delta$, since
$I_3$ is flipped and its image is last. This piece returns to $J$
in two steps. All the other pieces return in one. After rescaling $J$ to
unit length, the rows, flip set and lengths in their domain order are
\begin{equation}\label{odd-data}
 \pi'=\left\{\begin{array}{l}
 1,2,\ldots,2n+1\\
 5,6,\ldots,2n,2,1,2n+1,3,4
 \end{array}\right\},\qquad F'=\{2,\ldots,2n\},
\end{equation}
\[
 \frac{1}{1-\delta}
 (\lambda_1,\lambda_2,\delta,\lambda_3-\delta,\lambda_4,\ldots,
       \lambda_{2n-1},\lambda_{2n}-\delta).
\]
Here labels $3,4$ are the two pieces of the old $I_3$. The two one-sided
limits at the new cut differ by $\lambda_3$ before rescaling. The other
cuts are genuine by the same image-order test used for \eqref{initial}.
Every proper bottom prefix of \eqref{odd-data} contains a label larger
than its length, proving irreducibility.

Successive returns of a dense regular orbit meet every open subinterval
of $J$. The new cut belongs to the orbit of $c$. A finite internal orbit
involving a new endpoint would connect the orbit of $c$ to an original
endpoint or connect $c$ back to itself. The first possibility is excluded
by the choice of $c$ and the second by minimality of $T$. The original
singular orbits have dense continuations, which retain their visits to $J$.
This proves minimality with the same endpoint convention as in the even case.

Restriction and normalization, $\mu\mapsto\mu|_J/\mu(J)$, give a
bijection on ergodic probabilities. Indeed, from an induced measure
$\nu$ we recover the original probability by summing its masses over
the levels up to first return and dividing by the mean return time. Concretely, if $E$ is the piece of $I_3$ returning
in two steps and $\nu$ is an invariant probability on $J$, then for
every Borel set $B$ the recovered measure is
\[
 \mu(B)=\frac{\nu(B\cap J)+\nu(E\cap T^{-1}B)}{1+\nu(E)} .
\]
Up to sets of measure zero, each $T$-invariant set $B$ restricts to
a set $A=B\cap J$ invariant under the first return map. Conversely,
each such $A$ gives $B=A\cup T(A\cap E)$. By the formula above,
$0<\mu(B)<1$ exactly when $0<\nu(A)<1$, so ergodicity is preserved
in both directions. Hence the induced FIET has precisely
$n-1$ ergodic probabilities. This proves Theorem~\ref{main} for $2n+1$.

\subsection{Conclusion}
Theorem~\ref{main} establishes a lower bound for the maximal
number of distinct ergodic invariant probability measures
of a minimal FIET on $d$ intervals.
We conjecture that this bound is sharp.

\begin{conjecture}\label{conj:upper-bound}
For every integer $d\ge5$, a minimal FIET on $d$ intervals
has at most $\lfloor d/2\rfloor-1$ distinct ergodic
invariant probability measures.
\end{conjecture}

\end{document}